\documentclass[11pt, english]{article}

\usepackage[margin= 2.1 cm]{geometry}

\usepackage{amsthm}
\usepackage{amsmath}
\usepackage{amssymb}
\usepackage{xcolor}
\usepackage{mathrsfs}
\usepackage{setspace}
\usepackage{mathtools}
\usepackage{verbatim}
\usepackage{booktabs}
\usepackage{graphicx}
\usepackage[hidelinks]{hyperref}
\usepackage{cleveref}
\usepackage{appendix}
\usepackage[inline]{enumitem}
\usepackage{framed}
\usepackage{subcaption}
\usepackage{microtype,xurl}
\usepackage{caption}
\usepackage{listings}

\usepackage{floatrow}
\usepackage[T1]{fontenc}

\lstdefinestyle{verifier}{
  language=Python,
  basicstyle=\ttfamily\fontsize{8.1}{10.2}\selectfont,
  keywordstyle=\bfseries,
  commentstyle=\itshape,
  stringstyle=\ttfamily,
  showstringspaces=false,
  keepspaces=true,
  columns=fullflexible,
  breaklines=true,
  breakatwhitespace=false,
  numbers=left,
  numberstyle=\tiny,
  numbersep=7pt,
  xleftmargin=1.6em,
  aboveskip=0.8em,
  belowskip=0.8em,
  tabsize=4,
  upquote=true
}

\theoremstyle{plain}

\newtheorem*{thm*}{Theorem}
\newtheorem{thm}{Theorem}
\Crefname{thm}{Theorem}{Theorems}

\newtheorem*{lem*}{Lemma}
\newtheorem{lem}[thm]{Lemma}

\newtheorem*{claim*}{Claim}

\Crefname{claim}{Claim}{Claims}

\newtheorem{prop}[thm]{Proposition}
\Crefname{prop}{Proposition}{Propositions}

\newtheorem{cor}[thm]{Corollary}
\Crefname{cor}{Corollary}{Corollaries}

\Crefname{conj}{Conjecture}{Conjectures}

\Crefname{qn}{Question}{Questions}

\Crefname{obs}{Observation}{Observations}

\newtheorem{ex}[thm]{Example}
\Crefname{ex}{Example}{Examples}

\theoremstyle{definition}

\Crefname{prob}{Problem}{Problems}

\Crefname{defn}{Definition}{Definitions}

\newtheorem*{defn*}{Definition}

\theoremstyle{remark}
\newtheorem{remark}[thm]{Remark}

\newcommand{\eps}{\varepsilon}

\expandafter\def\expandafter\normalsize\expandafter{%
    \normalsize
    \setlength\abovedisplayskip{8pt}
    \setlength\belowdisplayskip{8pt}
    \setlength\abovedisplayshortskip{4pt}
    \setlength\belowdisplayshortskip{4pt}
}

\usepackage[square,sort,comma,numbers]{natbib}
 \setlist[itemize]{leftmargin=*}

 \newcommand{\R}{\mathbb R}
 
 \newcommand{\file}[1]{\mbox{\nolinkurl{#1}}}

\newcommand{\Q}{\mathbb Q}
\newcommand{\Z}{\mathbb Z}
\newcommand{\calO}{\mathcal O}
\newcommand{\calT}{\mathcal T}
\newcommand{\ep}{\mathsf e_p}
\DeclareMathOperator{\Span}{span}
\DeclareMathOperator{\trdeg}{trdeg}
\DeclareMathOperator{\ldim}{ldim}
\DeclareMathOperator{\rank}{rank}
\DeclareMathOperator{\Der}{Der}
\DeclareMathOperator{\Tr}{Tr}
\DeclareMathOperator{\Nm}{N}
\DeclareMathOperator{\ord}{ord}
\DeclareMathOperator{\ecl}{ecl}
\title{\bfseries The unit distance problem in typical $\ell_p$ norms}
\author{Karim Adiprasito\thanks{Sorbonne Université and Université Paris Cité, CNRS, IMJ-PRG, F-75005 Paris. Supported by Horizon Europe ERC Grant 101045750 (HodgeGeoComb). Email: \href{mailto:adiprasito@imj-prg.fr}{adiprasito@imj-prg.fr}} \and Matija Buci\'c\thanks{Faculty of Mathematics, University of Vienna, Vienna, Austria. This research was funded in whole or in part by the Austrian Science Fund (FWF) 10.55776/AST2416125. Email: \href{mailto:matija.bucic@univie.ac.at}{matija.bucic@univie.ac.at}. }}
\date{}
\begin{document}
\maketitle
\begin{abstract}
For a norm $\|\cdot\|$ on $\R^2$, let $U_{\|\cdot\|}(n)$ denote the maximum number of unit distances determined by $n$ points. Matou\v{s}ek asked whether the almost-linear bounds known for a typical planar norm also hold for a typical member of the family of $\ell_p$ norms. We prove that, for all but countably many real exponents $p>1$,
\[
 U_{\ell_p}(n)\leq\left(\frac12+o(1)\right)n(\log_2 n)^2.
\]
In the other direction, for every $p>1$ we construct $n$ points determining
\[
 \Omega\!\left(n\frac{\log n\,\log\log n}{\log\log\log n}\right)
\]
unit distances, with absolute implied constants. Thus the family of $\ell_p$ norms differs from a typical planar norm, for which the maximum is $(1-o(1))n\log_2 n$. The upper bound combines the power-Schanuel theorem of Bays--Kirby--Wilkie with a coordinate-span estimate, a layered-hypercube theorem of Axenovich--Sagdeev, and an independent-direction argument. The lower bound is elementary and has no exceptional exponents.
\end{abstract}

\section{Introduction}\label{sec:intro}
Erd\H{o}s' unit distance problem, raised in 1946~\cite{Erdos-unit-distance}, asks for the maximum number $U_{\|\cdot\|_2}(n)$ of unordered pairs at Euclidean distance one among $n$ distinct points in the plane. Up until very recently the best known upper bound was 
$U_{\|\cdot\|_2}(n)=O(n^{4/3})$, due to Spencer, Szemer\'{e}di and Trotter~\cite{SST-ub}. This has now been improved to $U_{\|\cdot\|_2}(n)=O(n^{4/3-\eps}),$ for some absolute constant $\eps>0$, in a recent preprint by OpenAI. Similarly, for many years the best lower bound was Erd\H{o}s' $n^{1+\Omega(1/\log\log n)}$. In 2026, a team at OpenAI obtained the first lower bound $n^{1+\eps}$ with a fixed $\eps>0$; see~\cite{alon2026remarks} for a companion account. Sawin~\cite{sawin2026explicit} subsequently obtained the explicit exponent $1.014$. Further quantitative improvements have since been reported; see, for example, Naslund~\cite{Naslund2026}. Surveys of the problem include~\cite{BMP-survey,szemeredi-survey}.

Erd\H{o}s and Ulam proposed studying unit distances in other normed spaces in the early 1980s~\cite{erdos-problem}. For a norm $\|\cdot\|$ on $\R^2$, write $U_{\|\cdot\|}(n)$ for the maximum number of unordered unit-distance pairs among $n$ distinct points. If the unit circle contains a line segment, then $U_{\|\cdot\|}(n)=\Theta(n^2)$. For a strictly convex norm, whose unit circle contains no line segment, the Euclidean upper-bound arguments extend to give $U_{\|\cdot\|}(n)=O(n^{4/3})$. Valtr~\cite{Va} constructed a strictly convex norm attaining $\Omega(n^{4/3})$ unit distances for every $n$; see also~\cite{solymosi2022arrangements} for further examples. Thus no improvement is possible for all strictly convex norms.

The question of how small $U_{\|\cdot\|}(n)$ can be was studied by Brass~\cite{Br0} and, in higher dimensions, by Brass, Moser and Pach~\cite{BMP-survey}. Matou\v{s}ek~\cite{matousek} proved that a typical planar norm, in the sense of Baire category, satisfies $U_{\|\cdot\|}(n)=O(n\log n\log\log n)$. Alon, Buci\'c and Sauermann~\cite{ABS} improved this to
\[
 U_{\|\cdot\|}(n)\leq n\log_2 n.
\]
Greilhuber, Schildkraut and Tidor~\cite{greilhuber2024more} proved the matching lower bound $(1-o(1))n\log_2 n$ for every planar norm. Consequently, a typical planar norm satisfies $U_{\|\cdot\|}(n)=(1-o(1))n\log_2 n$.

These Baire-category results concern the full space of norms and do not determine the behaviour within a prescribed family. Matou\v{s}ek~\cite{matousek} asked whether analogous bounds hold for a typical $\ell_p$ norm. We answer this question up to a logarithmic factor. Here and throughout the paper, a typical exponent means one outside a countable exceptional set. In particular, our conclusion holds both almost everywhere and on a comeagre subset of $(1,\infty)$, with the same exceptional set for all point configurations and all $n$.

\begin{thm}\label{thm:upper}
For all but countably many real numbers $p>1$,
\begin{equation}\label{eq:upper}
 U_{\ell_p}(n)\leq\left(\frac12+o(1)\right)n(\log_2 n)^2,
\end{equation}
where the $o(1)$ is uniform in $p$. 
\end{thm}
We note that for all but countably many exponents $p>1$, we have $U_{\ell_p}(n)\leq3n(\log n)^2$ for every integer $n\geq1$.

More precisely, the theorem holds for every exponentially transcendental $p>1$. The proof only requires that $p$ be transcendental and satisfy the power-Schanuel inequality stated in Section~\ref{sec:arithmetic}. Previously, even an $o(n^{4/3})$ upper bound for a typical exponent was not known. The theorem therefore distinguishes a typical $\ell_p$ norm from the Euclidean norm.

The next result shows that $\ell_p$ norms also differ from typical norms in the full space of planar norms.

\begin{thm}\label{thm:lower}
There are absolute constants $c>0$ and $n_0$ such that, for every real $p>1$ and every integer $n\geq n_0$,
\begin{equation}\label{eq:lower}
 U_{\ell_p}(n)\geq c n\,
          \frac{\log n\,\log\log n}{\log\log\log n}.
\end{equation}
\end{thm}

Thus every $\ell_p$ norm with $p>1$ admits asymptotically more than $n\log n$ unit distances, although for all but countably many exponents their number remains $n^{1+o(1)}$. 

\section{Proof outline and ideas}
For $p>1$, let
\[
 S_p=\{(x,y)\in\R^2:|x|^p+|y|^p=1\}
\]
be the unit circle of the planar $\ell_p$ norm, and write $U_p(n)$ for
the maximum number of unordered unit-distance pairs among $n$ distinct
points.

The combinatorial starting point for the upper bound is that a unit-distance graph
whose distinct edge directions are rationally independent embeds,
component by component, in an integer grid. Such a graph on $n$ vertices
has at most $\frac12n\log_2n$ edges; see
\cite[Lemma~4.3]{ABS} and Lemma~\ref{lem:grid} below.
We show that a rational vector space of dimension $q$ contains only
$O(q\log(q+1))$ unit directions. A weighted greedy argument then finds
rationally independent directions carrying an $\Omega(1/\log n)$
fraction of the edges of any unit-distance graph on $n$ points.
The integer-grid bound gives the desired $O(n\log^2n)$ upper bound.
This last step follows the independent-direction method of
\cite[Lemma~4.5]{ABS}.

The arithmetic input enters through the following coordinate-span
estimate. Exponential transcendence is recalled in
Section~\ref{sec:arithmetic}; all but countably many real numbers have
this property.

We use two bounds for the auxiliary graphs. For $t\geq1$, put
\[
 \Phi(t)=\frac t4\log_2t+t\log_2(\log_2t+2),\qquad
 \Psi(t)=\min\left\{\frac t2\log_2t,\Phi(t)\right\},
\]
and set $\Phi(0)=\Psi(0)=0$. The first term in $\Psi$ comes from the elementary integer-grid estimate; $\Phi$ is the explicit layered-hypercube bound of Axenovich--Sagdeev~\cite[Section~2]{AxenovichSagdeev2026}. In particular, $\Psi(t)=(\frac14+o(1))t\log_2t$.

\begin{thm}\label{thm:span}
Let $p>1$ be exponentially transcendental, let $F=\Q(p)$, and let
$X,Y\subseteq\R$ be nonzero finite-dimensional $F$-linear spaces.
If $D=\dim_FX+\dim_FY$, then
\begin{equation}\label{eq:span}
 \#\{(x,y)\in X\times Y:x,y>0,\ x^p+y^p=1\}
 \leq D+\Psi(D).
\end{equation}
If either coordinate space is zero, the set on the left is empty.
\end{thm}

No restriction on the coefficients expressing $x$ and $y$ in the
coordinate spaces is imposed. In particular, the coordinate projections
of a rational space of dimension $q$ each span an $F$-space of dimension
at most $q$. Applying the theorem and allowing coordinate reflections
gives the unit-direction estimate used above.

To prove Theorem~\ref{thm:span}, we construct an auxiliary valuation ring
and group the nonzero coordinates according to their classes modulo its
units. Distinct classes are linearly independent over $F$, so at most
$D$ classes occur. The ring also separates powers: if both $\gamma$ and
$\gamma^p$ are units, for $\gamma$ in the multiplicative group generated
by the coordinates, then $\gamma=1$. After deleting at most $D$
solutions, a normalization along a spanning forest turns the remaining
solutions into edges of a simple graph on at most $D$ vertices whose
distinct edge differences are rationally independent. Moreover, all edge differences have the same orientation between the two parts, so the grid embedding can be placed in two adjacent layers of a hypercube. The integer-grid estimate and its layered refinement now give \eqref{eq:span}.

The main algebraic step in constructing the ring is the following
statement. Recall that positive numbers are multiplicatively independent
if the only rational relation among their logarithms is the trivial one.

\begin{thm}\label{thm:shift}
Let $p>1$ be exponentially transcendental, and let
$\gamma_1,\ldots,\gamma_r>0$ be multiplicatively independent, where
$r\geq1$. Then
\[
 \gamma_1^{p-a},\ldots,\gamma_r^{p-a}
\]
are algebraically independent over $\Q(p)$ for all but at most $r$
integers $a$. In particular, some $a\in\{0,\ldots,r\}$ has this property.
\end{thm}

The power-Schanuel theorem of Bays--Kirby--Wilkie~\cite{BKW} supplies
the arithmetic nondegeneracy needed here. We use it to show that a
certain determinant, viewed as a polynomial in the shift $a$, is
nonzero. Its degree is at most $r$, so at most $r$ shifts can fail.
Remark~\ref{rem:sharpshifts} shows that this number of candidates is
optimal. The arithmetic and algebraic steps occupy
Sections~\ref{sec:arithmetic}--\ref{sec:ring}; the coordinate count and
the passage to unit distances are proved in
Sections~\ref{sec:count}--\ref{sec:consequences}. An elementary proof of
the valuation-ring extension used in the construction is included in
Appendix~\ref{app:extension}.

The lower bound uses the bipartite inclusion graph between the
$h$-subsets and the $(h-1)$-subsets of $[2h]$. This graph has
\[
 d_h=\binom{2h+1}{h}\quad\text{vertices},\qquad
 m_h=h\binom{2h}{h}\quad\text{edges},
\]
with $m_h$ of order $hd_h$. Adjacent subset sums differ by one term;
we use this identity to realize the edges as distinct unit vectors.
A finite progression $P$ built from their coordinate generators has at most $(8h)^{d_h}$
points. Each designated direction contributes at least $|P|/16$ unit edges. A covering by $16$ translates
proves this even when coefficient representations collide. The ratio
between $m_h$ and the logarithm of this point budget $(8h)^{d_h}$ is of order
$h/\log h$. Choosing $h$ of order $\log\log n$ and taking disjoint translates gives
Theorem~\ref{thm:lower}. This construction works for every $p>1$ and is
proved independently in Section~\ref{sec:lower}.

\subsection*{A further consequence: signed sums}
The coordinate-span theorem also bounds the number of unit vectors
obtainable by taking coordinatewise signed sums. For $k\geq1$ and
$x=(x_1,\ldots,x_k)\in[0,1]^k$, set
$y_j=(1-x_j^p)^{1/p}$ and
\[
 \mathcal B_p(x)=\left\{
 \left(\sum_{j=1}^k\sigma_jx_j,\sum_{j=1}^k\tau_jy_j\right):
 \sigma,\tau\in\{-1,1\}^k\right\}.
\]
Define
\[
 B_p(k)=\sup_{x\in[0,1]^k}|\mathcal B_p(x)\cap S_p|,
\]
where distinct points, rather than sign representations, are counted.
The precise bounds for signed sums and unit distances are as follows.

\begin{cor}\label{cor:bounds}
For every exponentially transcendental $p>1$,
\begin{align}
 B_p(k)&\leq8k+4\Psi(2k)+4 &&(k\geq1),\label{eq:binary}\\
 U_p(n)&\leq n\log_2n\left(2+\frac{\Psi(2n-2)}{n-1}\right) &&(n\geq2).\label{eq:unit}
\end{align}
\end{cor}
In particular, these bounds give $B_p(k)\leq(2+o(1))k\log_2k$ and \eqref{eq:upper}.

\noindent \textbf{Notation.}
We write $\log$ for the natural logarithm and $\log_2$ for the logarithm to base $2$. For a tuple $z$, set $\ldim_E(z)=\dim_E\Span_E\{z_i\}$. If $g=(g_1,\ldots,g_m)$ and $\alpha\in\Z^m$, write $g^\alpha=\prod_i g_i^{\alpha_i}$. For a rational subspace $A\subseteq\Q^m$, let $A_E=\Span_E A$. We use $\Der_E(K)$ for the $E$-derivations $K\to K$, and $\Tr_{K/L}$ and $\Nm_{K/L}$ for the trace and norm of a finite field extension. All fields have characteristic zero. Background on transcendence degree, trace and norm, and field derivations may be found in \cite[Tags \texttt{030D}, \texttt{0BIE}, \texttt{00RM}, \texttt{031U}]{Stacks}.

\section{The arithmetic input and preliminary identities}\label{sec:arithmetic}
\subsection{The power-Schanuel inequality}
Following \cite{BKW,Kirby}, a real number is exponentially algebraic if it is a coordinate of a nonsingular real zero of a square system of exponential-polynomial equations over $\Q$; otherwise it is exponentially transcendental. One may take the equations to be polynomials in $z_1,\ldots,z_t,e^{z_1},\ldots,e^{z_t}$. There are countably many systems, and their nonsingular real zeros are isolated. Thus the exponentially algebraic real numbers form a countable set. This set contains every algebraic real number.

Our arithmetic input is the numerical theorem for powers of Bays--Kirby--Wilkie~\cite{BKW}. Their proof in the real setting uses Ax's differential Schanuel theorem. We use the following form, which compares ordinary linear rank with algebraic rank. Recall that the transcendence degree of a field generated by a finite tuple is the largest size of an algebraically independent subtuple; algebraic independence means that no nonzero polynomial over the base field vanishes on that subtuple.

\begin{thm}[Bays--Kirby--Wilkie]\label{thm:PS}
Let $p$ be exponentially transcendental and put $F=\Q(p)$. Every finite real tuple $z=(z_1,\ldots,z_t)$ satisfies
\begin{equation*}\tag{PS}\label{eq:PS}
 \trdeg_F F(e^{z_1},\ldots,e^{z_t})+\ldim_F(z)
 \geq\ldim_\Q(z).
\end{equation*}
\end{thm}
\begin{proof}
Apply \cite[Theorem~1.3]{BKW} in the real exponential field with $C=\ecl(\varnothing)$. The closure properties of $\ecl$ are established in \cite{Kirby}. The real exponential kernel is zero, so the relative linear dimensions in that theorem are the displayed linear dimensions. Its transcendence-degree base is $C(p)$; replacing this by the subfield $F$ gives \eqref{eq:PS}.
\end{proof}
To interpret the inequality, suppose that $g_1,\ldots,g_m>0$ are multiplicatively independent. Their logarithms have rational rank $m$. If allowing coefficients from $F$ creates $s$ independent linear relations among these logarithms, then
\[
 \dim_F\Span_F\{\log g_1,\ldots,\log g_m\}=m-s,
 \qquad
 \trdeg_F F(g_1,\ldots,g_m)\geq s.
\]
Thus each new linear relation among the logarithms requires an algebraically independent parameter among the original numbers. For example, if $\gamma>0$ and $\gamma\ne1$, the logarithms of $\gamma$ and $\gamma^p$ have rational rank two but $F$-rank one. Consequently, $\gamma$ and $\gamma^p$ cannot both be algebraic over $F$. This does not assert that $\gamma^p$ itself is transcendental: taking $\gamma=2^{1/p}$ gives $\gamma^p=2$. 

Throughout Sections~\ref{sec:arithmetic}--\ref{sec:consequences}, it is enough to assume that $p>1$ is transcendental and satisfies \eqref{eq:PS}; we put $F=\Q(p)$. The tuple in \eqref{eq:PS} is arbitrary and may depend on $p$. These arithmetic assumptions are not imposed in Section~\ref{sec:lower}.

\subsection{Derivations and norms}
We recall the specific field-theoretic facts used below. A derivation of $L$ extends uniquely to a finite algebraic extension $K/L$. If $P(X)=\sum_i a_iX^i$ is the minimal polynomial of $x\in K$, the extension is determined by
\begin{equation}\label{eq:derextension}
 \partial x=-\frac{\sum_i(\partial a_i)x^i}{P'(x)}.
\end{equation}
The denominator is nonzero in characteristic zero, and the formula defines the extension on $L(x)$; iteration gives the general case. All derivations used in the proof are formal field derivations. In particular, no compatibility with real exponentiation is imposed.

\begin{lem}
\label{lem:dertest}
Let $K/F$ be a field extension and $h_1,\ldots,h_r\in K^\times$. If $\partial_1,\ldots,\partial_r\in\Der_F(K)$ satisfy
\[
 \det\left(\frac{\partial_jh_i}{h_i}\right)_{i,j=1}^r\ne0,
\]
then $h_1,\ldots,h_r$ are algebraically independent over $F$.
\end{lem}
\begin{proof}
Otherwise choose a nonzero $P\in F[X_1,\ldots,X_r]$ of minimal total degree with $P(h)=0$. Some partial derivative $P_i$ is nonzero and, by minimality, $P_i(h)\ne0$. Applying each $\partial_j$ gives
\[
 \sum_i h_iP_i(h)\frac{\partial_jh_i}{h_i}=0.
\]
The invertibility assumption contradicts $h_iP_i(h)\ne0$.
\end{proof}

\begin{lem}
\label{lem:tracenorm}
Let $K/L$ be finite and let a derivation $\partial$ of $L$ be extended to $K$. For $z\in K^\times$,
\begin{equation}\label{eq:tracenorm}
 \Tr_{K/L}\left(\frac{\partial z}{z}\right)
 =\frac{\partial\Nm_{K/L}(z)}{\Nm_{K/L}(z)}.
\end{equation}
\end{lem}
\begin{proof}
Choose an $L$-basis of $K$, let $M(z)$ denote the multiplication matrix of $z$, and let $Q$ have as its columns the coordinates of the derivatives of the basis elements. With $Z=M(z)$, the product rule gives
\[
 M(\partial z)=\partial Z+QZ-ZQ.
\]
Multiplication by $Z^{-1}$ and taking traces yield
\[
 \Tr_{K/L}(\partial z/z)
 =\operatorname{tr}(Z^{-1}\partial Z)
 =\frac{\partial(\det Z)}{\det Z},
\]
since the commutator terms have zero trace. This is \eqref{eq:tracenorm}.
\end{proof}
We will also use $\Nm_{K/L}(u)=u^{[K:L]}$ for $u\in L$ and multiplicativity of the norm. For a nonzero rational function $R(u)$, the function $uR'(u)/R(u)$ is regular at zero and
\begin{equation}\label{eq:order}
 \left.\frac{uR'(u)}{R(u)}\right|_{u=0}=\ord_{u=0}R.
\end{equation}
Indeed, write $R=u^eV$ with $V$ regular and nonzero at zero.

\section{Logarithmic relations and formal derivatives}\label{sec:nondeg}
The following lemma is the only use of \eqref{eq:PS} beyond the choice of $p$.

The point of introducing derivations is to detect algebraic independence by an invertible matrix, as in Lemma~\ref{lem:dertest}. A real identity among logarithms need not remain an identity when we replace logarithms by formal logarithmic derivatives. The next lemma says that independent $F$-linear relations among rationally independent logarithms give independent forms on the space of formal derivations. This is the precise nondegeneracy supplied by (PS).

\begin{lem}
\label{lem:nondeg}
Let $K\subseteq\R$ be finitely generated over $F=\Q(p)$, and let $g_1,\ldots,g_m\in K$ be positive with rationally independent logarithms. Suppose $c^{(1)},\ldots,c^{(s)}\in F^m$ are linearly independent over $F$ and
\[
 \sum_{v=1}^m c^{(i)}_v\log g_v=0\qquad(1\leq i\leq s).
\]
Then there exist $\partial_1,\ldots,\partial_s\in\Der_F(K)$ such that
\begin{equation}\label{eq:nondeg}
 \det\left(\sum_{v=1}^m c^{(i)}_v
                    \frac{\partial_jg_v}{g_v}\right)_{i,j=1}^s\ne0.
\end{equation}
\end{lem}
\begin{proof}
Put $S=\Span_F\{c^{(1)},\ldots,c^{(s)}\}$. If \eqref{eq:nondeg} fails for every choice of derivations, the corresponding columns span a proper subspace of $K^s$. Since the $c^{(i)}$ remain independent over $K$, there is a nonzero $b\in\Span_K S$ such that
\begin{equation}\label{eq:badb}
 \sum_{v=1}^m b_v\frac{\partial g_v}{g_v}=0
 \qquad\text{for every }\partial\in\Der_F(K).
\end{equation}
Scale $b$ so that one coordinate is $1$. Choose an $F$-basis $1=\lambda_1,\lambda_2,\ldots,\lambda_q$ of the span of its coordinates and write
\begin{equation}\label{eq:expand}
 b=\sum_{i=1}^q\lambda_i d^{(i)},\qquad d^{(i)}\in F^m.
\end{equation}
The coefficient matrix has rank $q$, so the $d^{(i)}$ are independent. Moreover,
\begin{equation}\label{eq:E}
 E:=F(b_1,\ldots,b_m)=F(\lambda_2,\ldots,\lambda_q),
 \qquad \trdeg_F E\leq q-1.
\end{equation}

If an $F$-linear equation vanishes on $b$, comparison of the $\lambda_i$-coefficients shows that it vanishes on every $d^{(i)}$. Applying this to equations over $F$ defining $S$ gives $d^{(i)}\in S$. Define
\begin{equation}\label{eq:WA}
 W=\{w\in\Q^m:w\cdot b=0\},\qquad A=W^\perp\subseteq\Q^m.
\end{equation}
The same coefficient comparison, now in rational equations, gives $d^{(i)}\in A_F$. Hence $S\cap A_F$ contains $q$ independent vectors.

Choose an integer rational basis $a_1,\ldots,a_t$ of $A$ and put $u_j=g^{a_j}$. The tuple $(\log u_1,\ldots,\log u_t)$ has rational rank $t$. Expressing the $d^{(i)}$ in the basis $a_1,\ldots,a_t$ gives $q$ independent $F$-linear relations on this tuple. Thus \eqref{eq:PS} implies
\begin{equation}\label{eq:transcendence}
 \trdeg_F F(u_1,\ldots,u_t)
 \geq t-\ldim_F(\log u_1,\ldots,\log u_t)\geq q.
\end{equation}
By \eqref{eq:E}, some $u=g^a$, with $a\in A\cap\Z^m$, is transcendental over $E$. Otherwise $E(u_1,\ldots,u_t)/E$ would be algebraic, contradicting \eqref{eq:transcendence}.

The extension $K/E$ is finitely generated. Extend $u$ to a transcendence basis and write
\[
 L=E(u,t_2,\ldots,t_e),\qquad n=[K:L].
\]
Extend $\partial/\partial u$ from $L$ to $K$. This is an $F$-derivation, so \eqref{eq:badb} applies. Taking the trace to $L$ and using Lemma~\ref{lem:tracenorm}, with $b_v\in E\subseteq L$, gives
\[
 \sum_{v=1}^m b_v
 \frac{\partial\Nm_{K/L}(g_v)}{\Nm_{K/L}(g_v)}=0.
\]
Regard the norms as rational functions of $u$ over $E(t_2,\ldots,t_e)$. Multiply by $u$ and evaluate at zero using \eqref{eq:order}. The resulting integer vector
\[
 v=(v_1,\ldots,v_m),\qquad
 v_j=\ord_{u=0}\Nm_{K/L}(g_j)
\]
satisfies $b\cdot v=0$, and hence belongs to $W$. Since $a\in W^\perp$, we have $a\cdot v=0$. On the other hand,
\[
 a\cdot v
 =\ord_{u=0}\Nm_{K/L}(g^a)
 =\ord_{u=0}\Nm_{K/L}(u)
 =\ord_{u=0}u^n=n>0,
\]
a contradiction.
\end{proof}

\section{Independent shifted powers}\label{sec:shift}
\begin{proof}[Proof of Theorem~\ref{thm:shift}]
Set $K=F(\gamma_1,\ldots,\gamma_r,\gamma_1^p,\ldots,\gamma_r^p)$. Extend $\log\gamma_1,\ldots,\log\gamma_r$ to a rational basis of the span of these logarithms together with $\log(\gamma_1^p),\ldots,\log(\gamma_r^p)$. Choose the additional basis elements from the same list and denote the corresponding positive elements of $K$ by $g_1,\ldots,g_m$, with $g_i=\gamma_i$ for $i\leq r$.

Let $\mathsf B\in\Q^{r\times m}$ satisfy
\[
 \log(\gamma_i^p)=\sum_{v=1}^m\mathsf B_{iv}\log g_v,
\]
and put $\mathsf A=[I_r\;0]$. The rows of $C(p)=\mathsf B-p\mathsf A$ are $F$-linear relations on the logarithms of the $g_v$. They are independent: the first $r$ columns form $\mathsf B_0-pI_r$, and $\det(\mathsf B_0-TI_r)\in\Q[T]$ is a nonzero polynomial, which cannot vanish at $p$.

Clearing denominators in each row of $\mathsf B$ gives an integer-power identity. Its logarithmic derivative shows that, for every $\partial\in\Der_F(K)$,
\begin{equation}\label{eq:logdergamma}
 \frac{\partial(\gamma_i^p)}{\gamma_i^p}
 =\sum_{v=1}^m\mathsf B_{iv}\frac{\partial g_v}{g_v}.
\end{equation}
Lemma~\ref{lem:nondeg}, applied to the rows of $C(p)$, therefore supplies $\partial_1,\ldots,\partial_r\in\Der_F(K)$ such that
\begin{equation}\label{eq:shiftpoly}
 \mathscr D(T)=\det\left(
 \frac{\partial_j(\gamma_i^p)}{\gamma_i^p}
 -T\frac{\partial_j\gamma_i}{\gamma_i}
 \right)_{i,j=1}^r\in K[T]
\end{equation}
satisfies $\mathscr D(p)\ne0$. Its degree is at most $r$.

For any integer $a$ with $\mathscr D(a)\ne0$, set $h_i=\gamma_i^p/\gamma_i^a$. The integer-power rule gives
\[
 \frac{\partial_jh_i}{h_i}
 =\frac{\partial_j(\gamma_i^p)}{\gamma_i^p}
 -a\frac{\partial_j\gamma_i}{\gamma_i}.
\]
Lemma~\ref{lem:dertest} implies that the $h_i$ are algebraically independent. At most $r$ integers are roots of $\mathscr D$, proving the theorem.
\end{proof}

\begin{remark}\label{rem:sharpshifts}
For any distinct integers $a_1,\ldots,a_r$, take $\gamma_i=2^{1/(p-a_i)}$. These numbers are multiplicatively independent: a rational relation on their logarithms would imply that $\sum_i q_i/(T-a_i)$ vanishes identically, and hence that every $q_i=0$. At the shift $a=a_i$, however, the $i$th shifted power equals $2\in F$. Thus any prescribed set of $r$ integer candidates can fail simultaneously, whereas every set of $r+1$ candidates contains a successful shift. 
\end{remark}

\section{A separating valuation ring}\label{sec:ring}

The ring constructed in this section is a device for keeping track of leading terms. For a model example, the order at $t=0$ of a nonzero rational function in $F(t)$ records the exponent of its first nonzero term. Rational functions of distinct orders are linearly independent over $F$, since the term of least order cannot cancel. We use the same principle in a larger field. The algebraic independence from Theorem~\ref{thm:shift} allows us to assign distinct weights to monomials; extending the resulting valuation ring preserves the leading-term argument.

We use the characterization of a valuation ring $\calO$ of $K$ by
\begin{equation}\label{eq:total}
 z\in\calO\quad\text{or}\quad z^{-1}\in\calO
 \qquad(z\in K^\times).
\end{equation}
For standard valuation-ring terminology, see \cite[Tag \texttt{00I8}]{Stacks}. Put $U=\calO^\times$ and write
\begin{equation}\label{eq:equiv}
 x\sim y\quad\Longleftrightarrow\quad x/y\in U.
\end{equation}
No numerical valuation on $K$ will be used.

\begin{lem}\label{lem:classes}
Suppose $F\subseteq\calO\subseteq K$ and \eqref{eq:total} holds. Elements of $K^\times$ in pairwise distinct classes under \eqref{eq:equiv} are linearly independent over $F$.
\end{lem}
\begin{proof}
The nonunits $\mathfrak m=\calO\setminus U$ form a proper ideal. Indeed, closure under multiplication by $\calO$ is immediate; for nonzero $x,y\in\mathfrak m$, total divisibility allows us to assume $x/y\in\calO$, so $x+y=y(1+x/y)\in\mathfrak m$.

Suppose $\sum_i c_ix_i=0$ with each $c_i\in F^\times$. Since $F^\times\subseteq U$, the terms $z_i=c_ix_i$ remain in distinct classes. Total divisibility gives an index $j$ such that $z_i/z_j\in\calO$ for all $i$. For $i\ne j$ these ratios are nonunits, and division by $z_j$ yields $1=-\sum_{i\ne j}z_i/z_j\in\mathfrak m$, a contradiction.
\end{proof}

\begin{prop}
\label{prop:separation}
Let $\Gamma\subseteq\R_{>0}$ be a finitely generated multiplicative group and put $K=F(\Gamma,\Gamma^p)$. There is a valuation ring $\calO$ of $K$ containing $F$ such that
\begin{equation}\label{eq:separation}
 \gamma\in\Gamma,\quad \gamma,\gamma^p\in\calO^\times
 \quad\Longrightarrow\quad\gamma=1.
\end{equation}
\end{prop}
\begin{proof}
Choose $\gamma_1,\ldots,\gamma_r$ from a generating list of $\Gamma$ whose logarithms form a rational basis for the logarithms of that list. If $r=0$, then $\Gamma=\{1\}$ and $\calO=K=F$ suffices. Otherwise Theorem~\ref{thm:shift} gives $a\in\{0,\ldots,r\}$ for which
\[
 h_i=\gamma_i^p/\gamma_i^a\qquad(1\leq i\leq r)
\]
are algebraically independent over $F$. Set $B=F(h_1,\ldots,h_r)$.

Choose the rationally independent real weights $w_i=p^{i-1}$. On the rational-function field $B$, define the monomial valuation
\begin{equation}\label{eq:monomial}
 \nu_0\!\left(\sum_\alpha c_\alpha h^\alpha\right)
 =\min_{c_\alpha\ne0}\sum_i\alpha_iw_i,
 \qquad c_\alpha\in F,
\end{equation}
and extend to quotients by subtraction. Algebraic independence makes this well-defined, and rational independence of the weights gives a unique least-weight monomial in every nonzero polynomial. Consequently \eqref{eq:monomial} is multiplicative and satisfies the valuation inequality. It is trivial on $F$.

Let $\calO_0$ be its valuation ring. Since $K$ is countable, Lemma~\ref{lem:ringextension} of Appendix~\ref{app:extension} gives a valuation ring $\calO$ of $K$ with $\calO\cap B=\calO_0$. In particular,
\begin{equation}\label{eq:unitintersection}
 \calO^\times\cap B=\calO_0^\times,
 \qquad F\subseteq\calO.
\end{equation}
For $n_i\in\Z$, rational independence of the weights implies
\begin{equation}\label{eq:monomialunit}
 \prod_i h_i^{n_i}\in\calO_0^\times
 \quad\Longleftrightarrow\quad n_1=\cdots=n_r=0.
\end{equation}

Suppose $\gamma\in\Gamma$ and $\gamma,\gamma^p\in\calO^\times$. Clearing denominators in its rational logarithmic coordinates gives
\[
 \gamma^N=\prod_i\gamma_i^{n_i},\qquad N\geq1,\quad n_i\in\Z.
\]
Thus
\begin{equation}\label{eq:directsep}
 \left(\frac{\gamma^p}{\gamma^a}\right)^N
 =\prod_i\left(\frac{\gamma_i^p}{\gamma_i^a}\right)^{n_i}
 =\prod_i h_i^{n_i}.
\end{equation}
The left side is a unit of $\calO$ and the right side lies in $B$. Equations~\eqref{eq:unitintersection}--\eqref{eq:monomialunit} give $n_i=0$ for all $i$. Hence $\gamma^N=1$, and positivity gives $\gamma=1$.
\end{proof}

\section{The coordinate-span bound}\label{sec:count}
We first record the independent-difference estimate used in the count. This is the integer-grid special case of \cite[Lemma~4.3]{ABS}.

\begin{lem}
\label{lem:grid}
Let $G$ be a simple graph on $N\geq1$ distinct vectors in a vector space over $\Q$. If every edge difference belongs to $\{\pm u_1,\ldots,\pm u_m\}$ for rationally independent $u_1,\ldots,u_m$, then
\begin{equation}\label{eq:grid}
 e(G)\leq\frac N2\log_2N.
\end{equation}
\end{lem}
\begin{proof}
Choose an origin in each connected component. Path displacements give unique integer coordinates in the independent vectors $u_i$, embedding the component into $\Z^m$ with every edge a unit coordinate step.

For a finite grid set, induct on its size $N$. If $N>1$, split across an integer level in a nonconstant coordinate into nonempty parts of sizes $a,b$. Crossing edges form a matching, so induction gives
\[
 e(G)\leq\frac a2\log_2a+\frac b2\log_2b+\min(a,b)
 \leq\frac{a+b}{2}\log_2(a+b).
\]
For $a\leq b$, the second inequality is equivalent, with $t=b/a\geq1$, to
\[
 (1+t)\log_2(1+t)-t\log_2t\geq2;
\]
the left side equals $2$ at $t=1$ and has positive derivative. Summing over component sizes $n_j$ gives
$\sum_j n_j\log_2n_j\leq N\log_2N$, proving \eqref{eq:grid}.
\end{proof}

\begin{lem}\label{lem:layered}
Let $G$ be a finite simple bipartite graph on $N$ distinct vectors in a rational vector space, with parts $A,B$. Suppose that there are
rationally independent vectors $u_1,\ldots,u_m$ such that every edge $ab$,
with $a\in A$ and $b\in B$, satisfies $a-b\in\{u_1,\ldots,u_m\}$.
Then
\[
 e(G)\leq\Phi(N),\qquad
 \Phi(t)=\frac t4\log_2t+t\log_2(\log_2t+2)\quad(t\geq1),
 \qquad\Phi(0)=0.
\]
\end{lem}
\begin{proof}
An isolated vertex contributes no edges. Work first in a connected component containing an edge, and choose a base vertex.
As in Lemma~\ref{lem:grid}, path displacements give unique integer
coordinates $\alpha(v)\in\mathbb Z^m$. Along an edge from $B$ to $A$,
one coordinate increases by one. Thus the sum of the coordinates is
constant on each part, taking values $k$ on $B$ and $k+1$ on $A$.
For each coordinate $i$, let $m_i$ and $M_i$ be its minimum and maximum
on the component, and associate with $v$ the subset
\[
 \{(i,j):m_i<j\leq\alpha_i(v)\}
 \subseteq\{(i,j):m_i<j\leq M_i\}.
\]
This map is injective, maps every edge to a hypercube edge, and maps
the two parts into two adjacent vertex layers. The explicit upper bound
proved in Section~2 of Axenovich--Sagdeev~\cite{AxenovichSagdeev2026}
therefore bounds the component's edge count by $\Phi$ of its order.
Finally, $\Phi(t)/t$ is increasing for $t\geq1$, so the bounds for the
components sum to at most $\Phi(N)$.
\end{proof}

\begin{proof}[Proof of Theorem~\ref{thm:span}]
The zero-space cases are immediate. Let $P$ be a nonempty finite set of positive solutions in $X\times Y$. Let $\Gamma$ be generated by all coordinates in $P$, and choose $\calO$ from Proposition~\ref{prop:separation}. Set $U=\calO^\times$ and use \eqref{eq:equiv} throughout.

\emph{Coordinate classes.}
By Lemma~\ref{lem:classes}, the numbers $s,t$ of classes occupied by the first and second coordinates satisfy
\begin{equation}\label{eq:classcount}
 s\leq\dim_FX,\qquad t\leq\dim_FY,\qquad N:=s+t\leq D.
\end{equation}
Put $\Delta=\Gamma\cap U$ and $\calT=\Delta^p$. If $\delta_1,\delta_2\in\Delta$ and $\delta_1^p\sim\delta_2^p$, then $\delta_1/\delta_2$ and its $p$-th power both lie in $U$. Separation gives $\delta_1=\delta_2$. Hence distinct elements of $\calT$ lie in distinct classes and are linearly independent over $F$.

\emph{Exceptional pairs.}
For a fixed first-coordinate class there is at most one $x$ with $x^p\in U$: two such elements would have a quotient and its $p$-th power in $U$, and therefore coincide. The equation determines the positive $y$ uniquely. Thus at most $s$ pairs have $x^p\in U$, and at most $t$ have $y^p\in U$. Delete their union, of size at most $N$, and call the remaining set $P'$. Since $x^p+y^p-1=0$, Lemma~\ref{lem:classes} implies
\begin{equation}\label{eq:equalpowered}
 x^p\sim y^p\qquad((x,y)\in P').
\end{equation}

\emph{Normalization.}
Form a bipartite graph on the $s$ first-coordinate classes and $t$ second-coordinate classes, joining two classes when they support a pair in $P'$. In each component choose a root representative and a rooted spanning tree. Suppose $R\in\Gamma$ represents an already assigned vertex and a tree edge is witnessed by coordinates $x,y$, with $x$ at that vertex. Put
\begin{equation}\label{eq:tree}
 \delta=x/R\in\Delta,\qquad S=y/\delta=yR/x.
\end{equation}
Then $S$ represents the new vertex and
\[
 S^p/R^p=y^p/x^p\in U.
\]
Proceeding along the tree gives representatives whose $p$-th powers are equivalent throughout each component. Assign arbitrary representatives at isolated vertices. Denote the left and right representatives by $A_i$ and $B_j$. Then
\begin{equation}\label{eq:normalized}
 A_i^p\sim B_j^p
 \quad\text{whenever classes }i,j\text{ support a pair in }P'.
\end{equation}
All representatives remain positive elements of $\Gamma$ in their assigned classes; they need not remain in $X$ and $Y$, which have already supplied \eqref{eq:classcount}.

\emph{Independent differences.}
Write a pair in $P'$ as $x=A_i\delta$, $y=B_j\epsilon$ with $\delta,\epsilon\in\Delta$. Equations~\eqref{eq:equalpowered} and \eqref{eq:normalized} imply $(\delta/\epsilon)^p\in U$. Since $\delta/\epsilon\in U$, separation gives $\delta=\epsilon$, and
\begin{equation}\label{eq:edge}
 A_i^p+B_j^p=(\delta^p)^{-1}\in\calT.
\end{equation}
Associate the pair with the edge between $A_i^p$ and $-B_j^p$. These are $N$ distinct real vertices: within each part their positive roots belong to distinct original classes, and the two parts have opposite signs. An edge determines $i,j$, then $\delta^p=(A_i^p+B_j^p)^{-1}$, and hence the original positive pair. Thus the graph is simple and has $|P'|$ edges. Its distinct edge differences belong to $\calT$ and are rationally independent.

Lemma~\ref{lem:grid} gives $|P'|\leq\tfrac12N\log_2N$. There is additional structure here: every edge difference from the right part to the left part belongs to $\calT$, with the same orientation. Lemma~\ref{lem:layered} therefore also gives $|P'|\leq\Phi(N)$, and hence $|P'|\leq\Psi(N)$. Restoring the deleted pairs and using that $\Psi$ is increasing,
\[
 |P|\leq N+\Psi(N)\leq D+\Psi(D).
\]
The bound is uniform over finite $P$, so it also bounds the full solution set. In particular, the dependence of $\Gamma$ and $\calO$ on $P$ introduces no additional exceptional exponents.
\end{proof}

\section{Unit distances and signed sums}\label{sec:consequences}
\subsection{Unit distances}
We use the weighted-independent-direction argument of \cite[Lemma~4.5]{ABS}, including the calculation for the real density constant that occurs here. A unit direction means a pair $\{u,-u\}$ with $u\in S_p$; its rational rank is computed after choosing one representative from each pair.

If $V\subseteq\R^2$ is a rational vector space of dimension $q\geq1$, put $W=\Span_F V$ and let $a\in\{0,1,2\}$ be the number of axis directions contained in $V$. Each such direction gives a nonzero vector in the kernel of one coordinate projection on $W$. Consequently, if $X,Y$ are the coordinate projections of $W$, then
\[
 D:=\dim_FX+\dim_FY
 =2\dim_FW-\dim_F\ker(\pi_x|_W)-\dim_F\ker(\pi_y|_W)
 \leq2q-a.
\]
If either projection is zero, there are at most $a\leq1$ unit directions. Otherwise Theorem~\ref{thm:span} bounds the number of positive coordinate pairs by $D+\Psi(D)$. Each pair gives at most two unit directions, according to the relative signs of its coordinates. Including the axis directions, the total is at most $2D+2\Psi(D)+a$. Since $\Psi$ is increasing and $D+a\leq2q$, this is at most
\begin{equation}\label{eq:directionrank}
 4q+2\Psi(2q).
\end{equation}
This also covers the zero-projection cases.

Fix a unit-distance graph on $n\geq2$ points. Its edge vectors lie in the rational span of the $n-1$ displacements from one base point. The function $\Psi(t)/t$ is increasing for $t\geq1$, since it is the minimum of two increasing functions. Thus every nonempty collection $\mathscr A$ of directions, of rational rank $q$, satisfies $1\leq q\leq n-1$ and
\begin{equation}\label{eq:density}
 |\mathscr A|\leq c_n\rank_\Q\mathscr A,
 \qquad c_n=4+\frac{2\Psi(2n-2)}{n-1}.
\end{equation}

Let $w_1\geq\cdots\geq w_m>0$ be the edge multiplicities of the distinct directions, and choose a rationally independent set greedily in this order. Write $J$ for its index set. For every prefix, the selected directions form a basis of that prefix, and \eqref{eq:density} gives
\[
 |J\cap\{1,\ldots,t\}|\geq t/c_n.
\]
With $w_{m+1}=0$, summation by parts yields
\begin{align*}
 \sum_{i\in J}w_i
 &=\sum_{t=1}^m(w_t-w_{t+1})|J\cap\{1,\ldots,t\}|\\
 &\geq\frac1{c_n}\sum_{t=1}^m(w_t-w_{t+1})t
 =\frac1{c_n}\sum_{i=1}^m w_i.
\end{align*}
By Lemma~\ref{lem:grid}, the edges in the selected directions number at most $\tfrac12n\log_2n$. Thus, the total number of edges is at most
\[
 \frac{c_n}{2}n\log_2n
 =n\log_2n\left(2+\frac{\Psi(2n-2)}{n-1}\right).
\]
The edgeless case is immediate. This proves \eqref{eq:unit}.

\begin{proof}[Proof of Theorem~\ref{thm:upper}]
For every exponentially transcendental $p>1$, Corollary~\ref{cor:bounds} and $\Psi(t)\leq\frac12t\log_2t$ give
\begin{equation}\label{eq:unit-elementary}
 U_p(n)\leq n\log_2n\bigl(\log_2(n-1)+3\bigr)\qquad(n\geq2).
\end{equation}
For $n\geq128$, this is at most
\[
 \frac{10}{7}\,n(\log_2n)^2
 =\frac{10}{7(\log2)^2}\,n(\log n)^2
 <3n(\log n)^2.
\]
For $2\leq n\leq127$, use $U_p(n)\leq\binom n2\leq3n(\log n)^2$. To check the last elementary inequality, the derivative of $g(x)=(x-1)/(\log x)^2$ has the sign of $\log x-2+2/x$, an increasing function on $[2,128]$. Hence $g$ attains its maximum there at an endpoint; both endpoint values are less than $6$. The case $n=1$ is immediate.

For the asymptotic improvement, put $L_n=\log_2(2n-2)$ and use $\Psi\leq\Phi$ in \eqref{eq:unit} to obtain
\begin{equation}\label{eq:unit-layered}
 U_p(n)\leq n\log_2n\left(\frac12L_n+2\log_2(L_n+2)+2\right).
\end{equation}
Since $L_n=\log_2n+O(1)$, this is $(\frac12+o(1))n(\log_2n)^2$. All estimates are uniform in $p$, and all but countably many real numbers are exponentially transcendental.
\end{proof}

\subsection{Binary spanning}
For the inputs in the definition of $\mathcal B_p(x)$, take
\[
 X=\Span_F\{x_1,\ldots,x_k\},\qquad
 Y=\Span_F\{y_1,\ldots,y_k\}.
\]
Their total dimension is at most $2k$. The absolute coordinates of every non-axis point of $\mathcal B_p(x)\cap S_p$ give a positive solution in $X\times Y$. By Theorem~\ref{thm:span} there are at most $2k+\Psi(2k)$ such pairs. Allowing four coordinate reflections and the four axis points gives
\[
 B_p(k)\leq8k+4\Psi(2k)+4.
\]
If one coordinate span is zero, only axis points occur. This proves \eqref{eq:binary} and completes Corollary~\ref{cor:bounds}.

\section{An elementary lower bound for every exponent}\label{sec:lower}
We prove Theorem~\ref{thm:lower}. Throughout this section, $p>1$ is arbitrary; neither exponential transcendence nor \eqref{eq:PS} is assumed. For finite $P\subset\R^2$, write $\ep(P)$ for its number of unordered unit-distance pairs, so $U_p(n)=\max_{|P|=n}\ep(P)$. All logarithms in this section are natural, and the absolute constant in \eqref{eq:lower} is not optimized.

\subsection{Distinct unit vectors}

The combinatorial object behind the construction is the inclusion graph between the $h$-subsets and the $(h-1)$-subsets of $[2h]$. Its vertices will supply coordinate generators, and its edges will supply unit directions. The formulas below use the fact that adjacent subset sums differ by a single summand. At the unperturbed value $t=0$, all these directions coincide; a small positive $t$ separates them while preserving the unit-circle identities.

Fix $p>1$ and an integer $h\ge2$. Write $[2h]=\{1,\ldots,2h\}$ and set
\[
 \mathcal A_h=\{A\subseteq[2h]:|A|=h\},\qquad
 \mathcal B_h=\{B\subseteq[2h]:|B|=h-1\}.
\]
We will use the two counting parameters
\begin{equation}\label{eq:lower-parameters}
 d_h=|\mathcal A_h|+|\mathcal B_h|=\binom{2h+1}{h},\qquad
 m_h=h\binom{2h}{h}.
\end{equation}
Let $s=h-\tfrac12$. For a sufficiently small positive real number $t$, put
\[
 r_j=1+jt,\qquad q_j=(1+jt)^{-p}\qquad (j\in[2h]),
\]
and define
\begin{equation}\label{eq:lower-roots}
 U_A=\left(\sum_{i\in A}q_i-s\right)^{1/p},\qquad
 V_B=\left(s-\sum_{i\in B}q_i\right)^{1/p}.
\end{equation}
At $t=0$, all radicands equal $1/2$. There are finitely many of them,
so they all belong to $(0,1)$ for sufficiently small $t>0$.
For $A\in\mathcal A_h$ and $j\in A$, define
\begin{equation}\label{eq:lower-directions}
 w_{A,j}=\bigl(r_jU_A,\ r_jV_{A\setminus\{j\}}\bigr).
\end{equation}
These are positive unit vectors, since
\[
 (r_jU_A)^p+(r_jV_{A\setminus\{j\}})^p
 =r_j^p q_j=1.
\]
We next verify that the $m_h$ vectors are distinct.

\begin{lem}\label{lem:lower-distinct}
For every $p>1$ and $h\ge2$, all sufficiently small $t>0$ make the
vectors in~\eqref{eq:lower-directions} pairwise distinct. In fact, their first
coordinates are pairwise distinct.
\end{lem}

\begin{proof}
Reindex a vector by $B=A\setminus\{j\}$ and $j\notin B$. The $p$th power
of its first coordinate is
\[
 F_{B,j}(t)=1+(1+jt)^p
       \left(\sum_{i\in B}(1+it)^{-p}-s\right).
\]
These auxiliary functions are real analytic on
$(-1/(2h),\infty)$, even where the roots in~\eqref{eq:lower-roots} are no
longer defined as positive real numbers.

Suppose that $F_{B,j}$ and $F_{C,k}$ agree on a neighborhood of zero.
Uniqueness of real power series implies that they agree throughout
$(-1/(2h),\infty)$. Taking $t\to+\infty$ gives
\[
 \lim_{t\to\infty}\frac{F_{B,j}(t)}{t^p}=-s j^p,
 \qquad
 \lim_{t\to\infty}\frac{F_{C,k}(t)}{t^p}=-s k^p.
\]
Hence $j=k$. Cancelling the common factor $(1+jt)^p$ now gives
\[
 \sum_{i\in B}(1+it)^{-p}
 =\sum_{i\in C}(1+it)^{-p}.
\]
Differentiating $r$ times at zero and cancelling the nonzero factor
$(-1)^r p(p+1)\cdots(p+r-1)$ yields
\begin{equation}\label{eq:lower-moments}
 \sum_{i\in B}i^r=\sum_{i\in C}i^r\qquad(r=1,2,\ldots).
\end{equation}
If $B\ne C$, let $M$ be the largest integer belonging to exactly one
of $B,C$. Cancel the common terms in~\eqref{eq:lower-moments}, divide by
$M^r$, and let $r\to\infty$. One side minus the other tends to $1$
or $-1$, a contradiction. Thus $B=C$.

Consequently, the difference of any two differently indexed functions
$F_{B,j}$ has a nonzero Taylor coefficient at zero. Its first nonzero
term shows that the difference is nonzero throughout some sufficiently
small positive interval. There are finitely many pairs, so one interval
$(0,\varepsilon)$ works for every pair. Intersect it with the interval
ensuring positivity in~\eqref{eq:lower-roots}. This proves the claim.
\end{proof}

From now on choose such a rational $t$. This is convenient for Remark~\ref{rem:spansharp}; the geometric argument below only requires that $t$ be real.

\begin{remark}[Sharpness of the coordinate-span estimate]\label{rem:spansharp}
The construction already shows that the order $D\log D$ in Theorem~\ref{thm:span} is best possible. Indeed, choose $t$ rational, put $F=\Q(p)$, and take
\[
 X=\Span_F\{U_A:A\in\mathcal A_h\},\qquad
 Y=\Span_F\{V_B:B\in\mathcal B_h\}.
\]
Since every $r_j$ is rational, the $m_h$ distinct vectors $w_{A,j}$ lie in $X\times Y$. The total dimension is at most $d_h$; enlarging the spaces if necessary makes it exactly $d_h$. The binomial formulas in~\eqref{eq:lower-parameters} give
\[
 \frac{m_h}{d_h}=\frac{h(h+1)}{2h+1}=\frac h2+O(1),\qquad
 \log_2d_h=2h+O(\log h).
\]
For the second estimate, use $2^{2h+1}/(2h+2)\leq d_h\leq2^{2h+1}$. Hence
\[
 m_h=\left(\frac14+o(1)\right)d_h\log_2d_h.
\]
Thus even the leading coefficient $1/4$ in the coordinate-span upper bound is sharp along the sequence $D=d_h$. The construction works for every $p>1$.
\end{remark}

\subsection{A finite progression with many edges}

For a positive integer $L$, let $I_L=\{0,1,\ldots,L-1\}$. For a vector
$g$, write $I_Lg=\{ag:a\in I_L\}$, and use $+$ for addition of sets.
Set
\[
 e_A=(U_A,0),\qquad f_B=(0,V_B).
\]
Each designated unit vector has the representation
\begin{equation}\label{eq:lower-four-terms}
 w_{A,j}=e_A+j(te_A)+f_B+j(tf_B),
 \qquad B=A\setminus\{j\}.
\end{equation}
Define the finite planar set
\begin{equation}\label{eq:lower-point-set}
 \begin{split}
 P_h={}&\sum_{A\in\mathcal A_h}\bigl(I_2e_A+I_{4h}(te_A)\bigr)+\sum_{B\in\mathcal B_h}\bigl(I_2f_B+I_{4h}(tf_B)\bigr).
 \end{split}
\end{equation}
Here a sum of sets consists of all sums obtained by choosing one point
from each summand. We make no assumption that different coefficient
choices give different points.

\begin{prop}\label{prop:lower-finite}
With $N_h=|P_h|$, we have
\begin{equation}\label{eq:lower-finite}
 N_h\le (8h)^{d_h},\qquad
 \ep(P_h)\ge\frac{m_h}{16}\,N_h.
\end{equation}
\end{prop}

\begin{proof}
There are $2\cdot4h=8h$ coefficient choices for each of the $d_h$
scalar groups in~\eqref{eq:lower-point-set}. Counting these choices gives
the upper bound on $N_h$.

Fix one vector $w=w_{A,j}$, and put $B=A\setminus\{j\}$, $e=e_A$,
$f=f_B$. Let $X$ be the sum of all groups in~\eqref{eq:lower-point-set}
except these two. Then
\[
 P_h=X+I_2e+I_{4h}(te)+I_2f+I_{4h}(tf).
\]
Consider the smaller set
\[
 R=X+I_{2h}(te)+I_{2h}(tf).
\]
Every $z\in R$ satisfies $z,z+w\in P_h$: adding $w$ sets the two
$I_2$ coefficients to $1$ and increases each of the two shortened
coefficients by $j\le2h$.

Moreover, $P_h$ is a union of at most $16$ translates of $R$. Indeed,
\[
 I_2=\{0\}\cup\{1\},\qquad
 I_{4h}=I_{2h}\cup(2h+I_{2h}),
\]
and there are two choices in each of the four selected coefficient
positions. Therefore
\[
 |P_h|\le16|R|.
\]
This inequality concerns actual point sets and is valid even if the
translates or coefficient representations overlap.

Each $z\in R$ gives the unit edge $\{z,z+w\}$. Since the first
coordinate of $w$ is positive, $z$ is the uniquely determined endpoint
with smaller first coordinate. Thus, distinct $z$ give distinct edges.
For the same reason, two different designated vectors cannot give
the same unordered edge: orienting that edge towards its larger first
coordinate determines its difference vector. Lemma~\ref{lem:lower-distinct}
now allows us to sum over all $m_h$ vectors, giving $\ep(P_h)\ge m_h|P_h|/16.$
\end{proof}

\begin{remark}
The general progression-counting method of
Greilhuber--Schildkraut--Tidor~\cite[Lemmas~4.4--4.5]{greilhuber2024more} gives stronger
overlap estimates. The elementary covering by $16$ translates above
is sufficient here and keeps the proof independent of that general
lemma. 
\end{remark}

The parameter tradeoff is now visible: there are $m_h=\Theta(hd_h)$ designated directions, while the logarithm of the point budget is $d_h\log(8h)$. Thus the gain over $n\log n$ will be of order $h/\log h$. The exponential growth of $d_h$ makes $h$ of order $\log\log n$.

\subsection{Passage to arbitrary cardinalities}

\begin{proof}[Proof of Theorem~\ref{thm:lower}]
Put $T_h=(8h)^{d_h}.$
For $n\ge T_2$, choose the largest integer $h\ge2$ for which $T_h\le n$.
Construct $P_h$ as above for the chosen exponent $p$. Since $N_h\le n$,
we can take $q=\left\lfloor\frac{n}{N_h}\right\rfloor$ 
mutually disjoint translates of $P_h$, then add distinct points to
obtain exactly $n$ points. Translations preserve all internal unit
edges. Since $\lfloor x\rfloor\ge x/2$ for $x\ge1$, we have
$qN_h\ge n/2$. Proposition~\ref{prop:lower-finite} therefore gives
\begin{equation}\label{eq:lower-copies}
 U_p(n)\ge\frac{m_h}{16}\,qN_h\ge\frac{m_h n}{32}.
\end{equation}

The binomial coefficients in~\eqref{eq:lower-parameters} satisfy
\begin{equation}\label{eq:lower-ratios}
 \frac{m_h}{d_h}=\frac{h(h+1)}{2h+1}>\frac h2,
 \qquad
 \frac{d_{h+1}}{d_h}=4-\frac{2}{h+2}.
\end{equation}
In particular, for $h\ge2$,
\[
 \log T_{h+1}
 =d_{h+1}\log(8(h+1))
 \le5d_h\log(8h).
\]
To see the last inequality, use $d_{h+1}<4d_h$,
$(h+1)/h\le3/2$, and $4\log(3/2)<\log(8h)$.
Maximality of $h$ implies $n<T_{h+1}$. Combining these facts with
\eqref{eq:lower-copies} gives the explicit intermediate estimate
\begin{equation}\label{eq:lower-intermediate}
 U_p(n)\ge\frac{n h\log n}{320\log(8h)}.
\end{equation}

To express $h$ in terms of $n$, use $d_2=10$ and $3<d_{h+1}/d_h<4$ to get
 $10\cdot3^{h-2}\le d_h\le10\cdot4^{h-2}.$
Thus $\log d_h$ is bounded above and below by positive absolute
multiples of $h$. Consequently,
\[
 \log\log T_h=\log d_h+\log\log(8h)=\Theta(h).
\]
The inequalities $T_h\le n<T_{h+1}$ now imply
\[
 h=\Theta(\log\log n),\qquad
 \log(8h)=\Theta(\log\log\log n).
\]
Here every implicit constant is absolute. Substitution
in~\eqref{eq:lower-intermediate} proves~\eqref{eq:lower} once $n_0$ is chosen
large enough. The parameter $t$ and the point positions depend on
$p,h$, but all the counting estimates and the thresholds in this
last step are independent of $p$. Hence $c$ and $n_0$ are absolute.
\end{proof}

\section{Concluding remarks}\label{sec:conclusion}
For all but countably many $p>1$, the results leave a gap between
\[
 n\frac{\log n\,\log\log n}{\log\log\log n}
 \qquad\text{and}\qquad n\log^2 n.
\]
Determining the correct order of $U_p(n)$ for a typical exponent remains open. Remark~\ref{rem:spansharp} shows that the coordinate-span estimate has both the correct order and the sharp leading coefficient, so an improvement in the order of the upper bound cannot come solely from strengthening that estimate as a function of dimension. One would need to use additional structure in the passage from coordinate spans to unit-distance graphs, or a different argument.

The lower-bound proof has a separate loss. The incidence graph gives $\Theta(hd_h)$ directions, but the progression uses $O(h)$ coefficient choices in each coordinate group. For the rational choice of $t$ made in the proof, this loss cannot be removed merely by counting collisions more carefully. Indeed, suppose $p$ is exponentially transcendental, put $F=\Q(p)$, and let $D$ be the sum of the dimensions of $\Span_F\{U_A\}$ and $\Span_F\{V_B\}$, before any enlargement of these spaces. Theorem~\ref{thm:span} gives
\[
 m_h\leq D\left(1+\tfrac12\log_2D\right).
\]
Since $D\leq d_h\leq2^{2h+1}$ and $m_h>hd_h/2$, we obtain
\[
 D>\frac{h}{2h+3}\,d_h\geq\frac14d_h\qquad(h\geq2).
\]
Choose $D$ coordinate generators that are independent over $F$, taking a basis from each axis. They are rationally independent as planar vectors. Their $t$-multiples and coefficients in $I_{4h}$ already give $(4h)^D$ distinct points of $P_h$. Consequently,
\[
 (4h)^{d_h/4}\leq |P_h|\leq(8h)^{d_h},
 \qquad \log|P_h|=\Theta(d_h\log h).
\]
Thus, a sharper cardinality estimate for this same progression cannot remove the factor $\log\log\log n$ from the lower bound obtained by counting the $m_h$ designated directions. 

It would also be interesting to determine which exponentially algebraic exponents admit an almost-linear upper bound; our argument does not address those exponents.
The recent proof of Schanuel's conjecture by OpenAI
extends our upper bounds to every real transcendental \(p>1\) that is algebraic over \(\mathbb Q(e,\pi)\), and in particular to \(p=e\) and \(p=\pi\).
Indeed, put \(F=\mathbb Q(p)\) and \(K=F(e,\pi,i)\), so that
\(\operatorname{trdeg}_{\mathbb Q}K\le 2\).
For a finite real tuple \(z\), write
\(m=\operatorname{ldim}_{\mathbb Q}(z)\),
\(d=\operatorname{ldim}_{F}(z)\), and
\(t=\operatorname{trdeg}_{F}F(e^z)\).
If \(1\notin\operatorname{span}_{\mathbb Q}\{z_j\}\),
then \((z,1,i\pi)\) has rational rank \(m+2\), and Schanuel's
theorem gives
\[
m+2\le \operatorname{trdeg}_{\mathbb Q}K(z,e^z)
     \le 2+t+d.
\]
If \(1\in\operatorname{span}_{\mathbb Q}\{z_j\}\), the augmented
tuple instead has rational rank \(m+1\), while an \(F\)-basis
of the span of \(z\) can be chosen to contain \(1\).
Consequently,
\[
m+1\le \operatorname{trdeg}_{\mathbb Q}K(z,e^z)
     \le 2+t+(d-1).
\]
Here we use that \(z\) is real and \(e^{i\pi}=-1\).
In either case \(t+d\ge m\), which is precisely the
power-Schanuel inequality (PS).
Since the upper-bound argument requires only this inequality
and the transcendence of \(p\), it applies to these exponents
with the same constants and uniformity.

\textbf{Acknowledgments.} We would like to thank Noga Alon and Jacob Tsimerman for useful discussions. This project was initiated in 2023 when both authors were members of the Institute for Advanced Study in Princeton. We would like to thank IAS for a wonderful and stimulating environment. 

\textbf{Statement on the use of AI.} The upper bound proof was found with the assistance of ChatGPT Pro 6 in mid September 2026. For the lower bound, it was used to lift the binary span tightness example to the geometric setting. 
ChatGPT 6.3 Astra managed to improve the upper bound in \Cref{thm:upper} to $o(n \log n \log \log n)$ and to improve the lower bound to $n \log n \log \log n (\log \log \log \log n)^{-O(1)}$. We decided to post the current writeup, as it has been digested and rewritten by the authors and might offer a simpler entry point for an interested reader. We plan to revise this submission with some of the new arguments once we have fully digested and rewritten them. The current drafts are available on request; the arguments are Lean-verified, assuming the Bays-Kirby-Wilkie Theorem. 

\providecommand{\MR}[1]{}
\providecommand{\MRhref}[2]{%
\href{http://www.ams.org/mathscinet-getitem?mr=#1}{#2}}

 \bibliographystyle{amsplain_initials_nobysame}
 \bibliography{ref}

\appendix
\section{An elementary countable extension argument}\label{app:extension}
We give the valuation-ring extension used in Proposition~\ref{prop:separation}. The argument applies to an arbitrary countable extension $K/B$, not necessarily an algebraic one.

\begin{lem}\label{lem:adjoin}
Let $R$ be a subring of a field, let $I$ be a proper ideal of $R$, and let $x\ne0$ belong to a containing field. Then
\begin{equation}\label{eq:adjoin}
 1\notin IR[x]\quad\text{or}\quad1\notin IR[x^{-1}].
\end{equation}
\end{lem}
\begin{proof}
Suppose both alternatives fail. Choose identities of individually minimal degrees
\[
 1=\sum_{i=0}^m a_ix^i,\qquad
 1=\sum_{j=0}^n b_jx^{-j},\qquad a_i,b_j\in I.
\]
Both degrees are positive. Interchanging $x$ and $x^{-1}$ if necessary, assume $m\geq n$. The second identity gives
\[
 (1-b_0)x^m=\sum_{j=1}^n b_jx^{m-j}.
\]
Multiply the first identity by $1-b_0$ and eliminate its highest-power term to obtain
\[
 1=b_0+\sum_{i=0}^{m-1}(1-b_0)a_ix^i
       +a_m\sum_{j=1}^n b_jx^{m-j}.
\]
All coefficients lie in $I$, and all exponents lie between $0$ and $m-1$, contradicting the minimality of $m$.
\end{proof}

\begin{lem}
\label{lem:ringextension}
Let $B\subseteq K$ be fields with $K$ countable, and let $\calO_0$ be the valuation ring of a real-valued valuation $\nu_0$ on $B$. Then there is a valuation ring $\calO$ of $K$ such that $\calO\cap B=\calO_0$.
\end{lem}
\begin{proof}
Let $\mathfrak m_0=\{0\}\cup\{b\in B^\times:\nu_0(b)>0\}$ and enumerate $K^\times$ as $x_1,x_2,\ldots$. Starting with $R_0=\calO_0$, construct an increasing sequence of subrings with $1\notin\mathfrak m_0R_j$. At step $j$, apply Lemma~\ref{lem:adjoin} to $I=\mathfrak m_0R_{j-1}$. Adjoin $x_j$ if this preserves the condition; otherwise adjoin $x_j^{-1}$. Set $\calO=\bigcup_jR_j$. Every nonzero element or its inverse belongs to $\calO$, so $\calO$ is a valuation ring. Also $1\notin\mathfrak m_0\calO$, since any contrary identity would already hold in some $R_j$.

Certainly $\calO_0\subseteq\calO\cap B$. If $b\in B^\times\setminus\calO_0$, then $b^{-1}\in\mathfrak m_0$, so $b\notin\calO$; otherwise $1=b^{-1}b\in\mathfrak m_0\calO$. Hence $\calO\cap B=\calO_0$.
\end{proof}

\end{document}